\documentclass[11pt,reqno]{amsart}
\usepackage[a4paper,margin=28mm]{geometry}
\usepackage{amsmath,amssymb,amsthm,mathtools}
\usepackage[hidelinks]{hyperref}
\newtheorem{theorem}{Theorem}[section]
\newtheorem{proposition}[theorem]{Proposition}
\newtheorem{lemma}[theorem]{Lemma}
\newtheorem{corollary}[theorem]{Corollary}
\theoremstyle{definition}\newtheorem{example}[theorem]{Example}
\theoremstyle{remark}\newtheorem{remark}[theorem]{Remark}

\newcommand{\Z}{\mathbb Z}\newcommand{\R}{\mathbb R}
\DeclareMathOperator{\supp}{supp}
\DeclareMathOperator{\ord}{ord}

\numberwithin{equation}{section}
\begin{document}
	\title[Spectral dilations and mock Fourier divergence]{Spectral dilations and mock Fourier divergence for two-seed Cantor spectra}
	\author{Wen-Hui Ai}
	\author{Qi-Kun Jiang}
	\author{Xiao-Jun Lei*}
    \address{Key Laboratory of Computing and Stochastic Mathematics (Ministry of Education), School of Mathematics and Statistics, Hunan Normal University, Changsha, Hunan 410081, P.~R.~China}
\email{awhxyz123@163.com(W.H. A)}
\email{jqkmath@163.com(Q.K. J)}
\email{lxjmath123@163.com(X.J. L)}
	
	\thanks{Corresponding author: Xiao-Jun Lei. The research is supported in part by the NNSF of China (No. 12371072) and the Hunan Provincial NSF (No. 2024JJ3023).}
	\date{}
\makeatletter
\@namedef{subjclassname@2020}{\textup{2020} Mathematics Subject Classification}
\makeatother
\subjclass[2020]{42C05, 28A80, 11A07, 42A65}
\keywords{Hadamard triple, two-seed canonical spectra, spectral eigenvalues, mock Fourier series, Dirichlet kernels, pointwise divergence}
	\begin{abstract}
For even $N\ge4$, we study the canonical spectrum of $\mu_{N,\{0,N/2\}}$ generated by the digits $\{0,N-1\}$ and the seed $\{0,-1\}$. We obtain explicit sufficient conditions for its integer dilations to remain spectra. For every such dilation, the Dirichlet-kernel $L^1$ norms satisfy linear lower bounds along periodic subsequences on a countable dense set. Consequently, a residual set of real continuous functions has unbounded mock Fourier sums at every point of this set. The same divergence holds for suitable finite-level Poisson and heat regularizations.
\end{abstract}
	\maketitle
	\enlargethispage{3pt}
	
	\section{Introduction}
A Borel probability measure $\mu$ on $\R^d$ is called a \emph{spectral measure} if there is a countable set $\Lambda\subset\R^d$ such that
\[
 E(\Lambda)=\{e_\lambda(x)=e^{2\pi i\langle\lambda,x\rangle}:\lambda\in\Lambda\}
\]
is an orthonormal basis of $L^2(\mu)$. The set $\Lambda$ is a \emph{spectrum} of $\mu$, and $(\mu,\Lambda)$ is a spectral pair. A measurable set $\Omega\subset\R^d$ of positive finite Lebesgue measure is spectral when its normalized Lebesgue measure is spectral.

The subject originates in Fuglede's work \cite{Fuglede} on commuting self-adjoint extensions of partial differential operators. He conjectured that a set is spectral if and only if it tiles Euclidean space by translations, and proved the equivalence for lattice spectra and lattice tilings. Although the conjecture is proved to be false for $\mathbb{R}^n$ with $n\ge3$ (e.g., see \cite{KM,FMM,Tao}), it is still open in dimensions $1$ and $2$. A recent preprint of Zhang \cite{Zhang} proposes counterexamples to both implications in dimension two. Nevertheless, the conjecture holds for certain classes of Borel sets. For convex bodies, Lev--Matolcsi \cite{LM} established the equivalence in every dimension.

In 1998, Jorgensen--Pedersen \cite{JP} constructed the first singular continuous
	spectral measures. Their quarter-Cantor measure
	$\mu_{4,\{0,2\}}$ is generated, with equal weights, by the maps
	$x\mapsto x/4$ and $x\mapsto(x+2)/4$. It has the spectrum
	\begin{equation}\label{standardquarter}
		\Gamma_0=\left\{\sum_{j=0}^{n}\varepsilon_j4^j:n\ge0,\ \varepsilon_j\in\{0,1\}\right\}.
	\end{equation}
	Strichartz \cite{Str00} and \L aba--Wang \cite{LW} constructed
    further examples by means of finite Fourier systems. This approach
    is expressed in terms of Hadamard triples. In one dimension,
    \L aba--Wang \cite{LW} proved spectrality of the corresponding
    self-similar measures; the higher-dimensional result was established
    by Dutkay--Haussermann--Lai \cite{DHL}. Extreme cycles give an
    explicit construction of spectra \cite{DJ}. Related finite Fourier constructions also appear in the study of arbitrary and random convolutions \cite{DL}. Once spectrality is known, one may ask whether a given orthogonal set of exponentials is complete in $L^2(\mu)$.

	A singular spectral measure may have both $\Lambda$ and
	$t\Lambda$ as spectra for some $t>1$; see \cite{Str00,LW}.
	For a fixed spectral pair, the corresponding set of multipliers is
	\[
	\mathcal E(\mu,\Lambda)=\{t>0:t\Lambda\text{ is a spectrum of }\mu\}.
	\]
	If the spectrum is allowed to vary, one instead considers
	\[
	\mathcal E(\mu)=\bigcup_{\Gamma\text{ a spectrum of }\mu}\mathcal E(\mu,\Gamma).
	\]
	Their elements are called spectral eigenvalues of the pair and of the measure, respectively.
	Complex conjugation accounts for negative multipliers, so we
	consider only positive ones.
	
	For the fixed spectrum \eqref{standardquarter},
    Dutkay--Haussermann \cite{DH} studied completeness through
    extreme cycles, primitive incomplete integers, and multiplicative
    orders. Dutkay--Kraus \cite{DK} treated more general even
    dilations. Chi--He--Wu \cite{CHW} studied the corresponding
    problem for $N$-Bernoulli convolutions, obtaining density results
    and sufficient conditions for complete integers. They also proved
    that completeness is preserved under certain factors dividing
    the dilation \cite[Theorem~2.12]{CHW}.
    Rational rescaling and maximal orthogonal systems were studied
    by Dai \cite{Dai}, and a three-digit class was considered by
    He--Tang--Wu \cite{HTW}. When the spectrum is allowed to vary,
    Fu--He \cite{FH} and Fu--He--Wen \cite{FHW} obtained results
    for random convolutions and spectral Bernoulli convolutions.

	Kong--Li--Wang \cite{KLW} connected spectral eigenvalues with
	rational points in self-similar sets.
	For a fixed canonical pair generated by an integer Hadamard triple
	$(N,B,L)$, Wang \cite{Wang} obtained a rational-lattice criterion.
	He proved that complete prime multipliers have positive lower
	relative density to the set of all primes whenever $\#B<N^{0.677}$.
	For a fixed finite set of primes coprime to $N$, he also
    showed that completeness of one sufficiently large common power
    implies completeness of every product of these primes,
    provided $\#B<N$. Here we consider completeness and summation with respect to a fixed spectrum and its integer dilations.

	The choice of spectrum also determines the behavior of its Fourier expansions. Let $(\mu,\Lambda)$ be a spectral pair and let
    $\Lambda_n\uparrow\Lambda$ be prescribed finite levels.
    The corresponding mock Fourier sums are the orthogonal
    projections onto $\operatorname{span}E(\Lambda_n)$.
    They converge in $L^2(\mu)$, whereas their pointwise and
    uniform convergence depend on the spectrum and the choice
    of finite levels.
    Strichartz \cite{Strichartz} proved uniform convergence for
    continuous functions in the standard quarter-Cantor case.
    Fu--Tang--Wen \cite{FTW} constructed spectra with several
    modes of convergence for generalized Bernoulli convolutions.
    Tang--Wu \cite{TW} proved a weak-type $(1,1)$ maximal estimate
    and almost-everywhere convergence for $L^1$ functions with
    respect to the standard middle-fourth spectrum.

    The same measure may also admit spectra for which mock
    Fourier sums diverge. Dutkay--Han--Sun \cite{DHS} obtained
    exponential lower bounds for certain Dirichlet-kernel $L^1$
    norms. Their logarithmic-integral and transfer-operator criteria
    give continuous functions with unbounded sums at the origin;
    one example is the spectrum $17\Gamma_0$ for the quarter-Cantor
    measure. Pan--Ai \cite{PA} gave a maximal-operator criterion
    for divergence on sets of positive measure and applied it to
    the same example. Their result concerns $L^1(\mu)$ functions.

	For even $N\ge4$, we study these questions for the two-seed canonical spectra generated by the triples
	\[ (N,\{0,N/2\},\{0,N-1\}). \]
	Their finite levels start from $\{0,-1\}$, whereas the usual digit construction starts from $\{0\}$. The additional frequency is essential for completeness. For this family we obtain explicit complete dilations and prove pointwise divergence for every complete dilation, with quantitative lower bounds for the kernels.

\subsection{Spectral dilations}
	We use the Hadamard-triple convention of \cite{LW,DHL} and the
	canonical construction of \cite{KLW,Wang}.
	Let $N\ge3$ be an integer, and let $B,L\subset\Z$ be finite sets
	such that
	\begin{equation}\label{setup}
		0\in B\cap L,\qquad 2\le m=\#B=\#L<N,\qquad
		\left(m^{-1/2}e^{2\pi i b\ell/N}\right)_{b\in B,\ell\in L}\text{ is unitary}.
	\end{equation}
	Write $d=\gcd\{|b|:b\in B\}>0$ and
	$\tau_b(x)=(x+b)/N$.
	By Hutchinson's theorem \cite{Hutchinson}, these contractions
	have a unique invariant probability measure
	\[
	\mu=\mu_{N,B}=\frac1m\sum_{b\in B}(\tau_b)_*\mu,
	\qquad X=\supp\mu=K(N,B),
	\]
	where
	\[
	K(N,A)=\left\{\sum_{j=1}^{\infty}a_jN^{-j}:a_j\in A\right\}.
	\]
	Put $K=K(N,L)$. Define the canonical seed $\Lambda_0$ and finite levels by
	\begin{equation}\label{canonical}
		C=K\cap d^{-1}\Z,\quad \Lambda_0=-C,\quad \Lambda_{n+1}=N\Lambda_n+L.
	\end{equation}
	We write $\Lambda=\bigcup_{n\ge0}\Lambda_n$.
	Kong--Li--Wang \cite[Proposition 3.6]{KLW} proved that these
	levels are nested and that $\Lambda$ is a spectrum of $\mu$;
	see also \cite[Proposition 2.3]{Wang}.
	The construction includes the seeds associated with all extreme cycles
    \cite{DJ,DHS}. The necessity of doing so is illustrated in
    Example~\ref{missingseed}.
	
	As in \cite{DH,Wang}, a positive integer $t$ is called
	\emph{complete} if $t\Lambda$ is a spectrum of $\mu$.
	The equivalence between completeness and the lattice condition
    below is due to Wang \cite[Proposition~3.1]{Wang}.
    Using the cycle algorithm of \cite[Section~1.1]{DHS}, we reformulate Wang's lattice criterion as a finite graph test and obtain an explicit upper bound on the word lengths to be checked.
	
	\begin{proposition}\label{mainarith}
		Assume \eqref{setup}, and let $t\ge1$ be an integer coprime to $N$. Set
		\[
		\alpha=\frac{\min L}{N-1},\quad\beta=\frac{\max L}{N-1},\quad
		V_t=\Z\cap[td\alpha,td\beta],\quad H_t=\#V_t.
		\]
		On $V_t$ define the partial map
		\begin{equation}\label{map}
			F_t(k)=\frac{k+td\ell}{N}
		\end{equation}
		when some $\ell\in L$ makes the right-hand side an integer in $V_t$, and leave it undefined otherwise. There is at most one such digit. If $\mathcal C_t$ is the set of cycle vertices, then
		\begin{equation}\label{cycleid}
			\mathcal C_t=td\bigl(K\cap(td)^{-1}\Z\bigr).
		\end{equation}
		The following are equivalent:
		\begin{enumerate}
			\item $t$ is complete;
			\item $K\cap(td)^{-1}\Z=K\cap d^{-1}\Z$;
			\item $t\mid k$ for every $k\in\mathcal C_t$;
			\item for every $1\le r\le H_t$ and every $S=\sum_{j=0}^{r-1}\ell_jN^j$, $\ell_j\in L$,
			\begin{equation}\label{wordtest}
				(N^r-1)\mid tdS\quad\Longrightarrow\quad(N^r-1)\mid dS.
			\end{equation}
		\end{enumerate}
		Moreover, $H_t\le\lfloor td(\beta-\alpha)\rfloor+1$, where $\lfloor x\rfloor$ denotes the greatest integer less than or equal to $x$.
	\end{proposition}
	
	We now specialize to a two-digit family.
	The canonical construction in \eqref{canonical} gives the
	representation
	\[
	\Lambda=\bigcup_{n\ge0}\left\{
	\sum_{j=0}^{n-1}\ell_jN^j-N^nc:
	\ell_j\in L,\ c\in K(N,L)\cap d^{-1}\Z
	\right\},
	\]
	where the sum for $n=0$ is zero.
	
	For even $N\ge4$, take $B=\{0,N/2\}$ and $L=\{0,N-1\}$.
	Then $d=N/2$ and
	$K(N,L)\subset[0,1/N]\cup[1-1/N,1]$.
	Every point of $d^{-1}\Z\cap(0,1)$ lies in the first-level gap.
	Hence $K(N,L)\cap d^{-1}\Z=\{0,1\}$.
	The two seeds give two branches of the canonical spectrum.
	Using the identity
	\[
	(N-1)\sum_{j=0}^{n-1}\varepsilon_jN^j-N^n
	=-1-(N-1)\sum_{j=0}^{n-1}(1-\varepsilon_j)N^j,
	\]
	we obtain
	\begin{equation}\label{analyticpair}
		\begin{split}
			\mu_N&=\mu_{N,\{0,N/2\}},\qquad
			\mathcal G_N=\left\{\sum_{j=0}^{n-1}\varepsilon_jN^j:
			n\ge0,\ \varepsilon_j\in\{0,1\}\right\},\\
			\Lambda_N&=(N-1)\mathcal G_N
			\mathbin{\dot\cup}\bigl(-1-(N-1)\mathcal G_N\bigr).
		\end{split}
	\end{equation}
	We call $\Lambda_N$ the \emph{two-seed canonical spectrum}; its two seeds are the negatives of the extreme fixed points 0 and 1 of the frequency-side iterated function system. The pair $(\mu_N,\Lambda_N)$ is the canonical spectral pair
	generated by $(N,\{0,N/2\},\{0,N-1\})$. Its finite levels are
	\[
	\Lambda_{N,0}=\{0,-1\},\qquad
	\Lambda_{N,n+1}=N\Lambda_{N,n}+\{0,N-1\}.
	\]
	For a complete integer $t$, we use the finite levels
    $t\Lambda_{N,n}$ to define the mock Fourier sums, and the full
    spectrum $t\Lambda_N$ to define the Poisson and heat means.
    \begin{example}\label{missingseed}
    	For $(4,\{0,2\},\{0,3\})$, $K\subset[0,1/4]\cup[3/4,1]$, so $C=K\cap\tfrac12\Z=\{0,1\}$. Hence $-1\in\Lambda$. The finite-expansion set
    	\[
    	\Gamma=\left\{\sum_{j=0}^{n}\ell_j4^j:n\ge0,\ \ell_j\in\{0,3\}\right\}
    	\]
    	is a proper subset of $\Lambda$, since $\Gamma\subset[0,\infty)$. By the canonical spectrum theorem, $e_{-1}$ is a nonzero vector orthogonal to every $e_\gamma$, $\gamma\in\Gamma$. Thus $\Gamma$ is incomplete. The seed $-1$ supplies the missing branch in this example.
  		Thus the spectrum considered here differs from
    	both $\Gamma_0$ in \cite{Strichartz,TW} and $17\Gamma_0$ in
    	\cite{DHS,PA}.
	\end{example}
	The two-seed family used in the remaining results is
	\begin{equation}\label{familysetup}
		N\ge4\text{ even},\qquad B=\{0,N/2\},
		\qquad L=\{0,N-1\}.
	\end{equation}
	In this family, we write $\mu=\mu_N$, $\Lambda=\Lambda_N$,
	and $\Lambda_n=\Lambda_{N,n}$.
	The two-seed construction has seed $\{0,-1\}$.
	Our first result gives a sufficient congruence condition for
	an integer to be complete.
	
	\begin{theorem}\label{smallcongruence}
		Assume \eqref{familysetup}, and let $t>1$ be an integer coprime to $N$. If
		\[
		N^j\equiv\pm a\pmod t
		\]
		for some integers $j\ge0$ and $2\le a\le N-1$, then $t$ is complete for $(\mu_N,\Lambda_N)$.
	\end{theorem}
	
	The next theorem shows that completeness is preserved under
	multiplication of odd integers whose prime divisors
	divide $N$.
	\begin{theorem}\label{oddfactorclosure}
		In \eqref{familysetup}, suppose that the positive integer
		$t$ is complete. Let $p$ be a positive odd integer whose
		prime divisors all divide $N$. Then $tp$ is complete.
	\end{theorem}
	
	Taking $t=1$ gives the following family of complete integers.
	
	\begin{corollary}\label{oddpowers}
		In \eqref{familysetup}, let $p$ be a positive odd integer
		whose prime divisors all divide $N$. Then $p$ is complete.
	\end{corollary}
	
	We next investigate mock Fourier expansions associated with arbitrary complete integer dilations of the two-seed canonical spectrum.

	\subsection{Fourier divergence for complete dilations}
	    We consider the two-seed canonical spectra $\Lambda_N$ and their
    complete integer dilations for every even $N\ge4$.
    Theorem~\ref{family} gives linear lower bounds for the
    Dirichlet-kernel $L^1$ norms along periodic subsequences
    at every point of a countable dense set $\mathcal P_{N,t}$.
    Completeness excludes additional critical cycles of the
    transfer operator. A sufficiently long constant block then
    gives the strict inequality needed for the lower bound.
    The Baire category theorem yields simultaneous unboundedness
    on $\mathcal P_{N,t}$ for a residual set of real continuous
    functions. For $t=1$, this set of points consists of all
    nonendpoint periodic points of $X$.

    Under a suitable sine-sum condition, Ai, Jiang and Lei
    \cite[Theorems~1.1 and~1.2]{AJL} prove convergence for signed two-digit
    frequency sets of the form
    \[
    \Gamma_\tau^\sigma=
    \bigcup_{n\ge0}\left\{\tau\sum_{j=0}^{n-1}
    \sigma_{j+1}N^j\varepsilon_j:\varepsilon_j\in\{0,1\}\right\},
    \qquad \sigma_j\in\{-1,1\},
    \]
    where $\tau$ is a nonzero odd integer. Their sufficient
    condition is recalled in \eqref{AJLcondition} below.
    When $\tau=N-1$, every frequency in $\Gamma_\tau^\sigma$
    is divisible by $N-1$, so this set omits the canonical
    frequency $-1$. Thus their convergence theorem and our
    divergence theorem concern different frequency sets.

    We also consider Poisson and heat summation on $t\Lambda_N$.
    The unboundedness of Dirichlet sums persists under finite-level
    regularization at the scales in Corollary~\ref{regularization}.
    For the full means, we prove strong $L^2$ convergence and
    derive two-branch kernel formulas. Their pointwise
    unboundedness is reduced to a separate kernel-norm estimate
    in Proposition~\ref{fullcriterion}.

	The Fourier transform of a Borel probability measure $\mu$ on $\R$
	is defined by
	\[
	\widehat{\mu}(\xi)
	=\int_{\R} e^{-2\pi i \xi x}\,d\mu(x),
	\qquad \xi\in\R.
	\]
	
	For $f\in L^1(\mu)$, write
	$\widehat f(\lambda)=\int_X f(y)e^{-2\pi i\lambda y}\,d\mu(y)$.
	Following \cite{Str00,Strichartz}, define the mock Fourier
	partial sums by
	\begin{equation}\label{sums}
		\begin{split}
			S_nf(x)&=\sum_{\lambda\in\Lambda_n}
			\left(\int_Xf(y)e^{-2\pi i\lambda y}\,d\mu(y)\right)e^{2\pi i\lambda x}\\
			&=\int_XD_n(x-y)f(y)\,d\mu(y),\qquad
			D_n(u)=\sum_{\lambda\in\Lambda_n}e^{2\pi i\lambda u}.
		\end{split}
	\end{equation}
	For the family \eqref{familysetup}, let $\mathcal P_N$ be the set
	of periodic points whose coding block contains both spatial digits.
	Explicitly,
	\begin{equation}\label{periodicset}
		\mathcal P_N=\left\{\frac{\sum_{j=1}^ra_jN^{r-j}}{N^r-1}:
		r\ge2,\ a_j\in\{0,N/2\},\ \{a_1,\ldots,a_r\}=\{0,N/2\}\right\}.
	\end{equation}
	These are precisely the periodic points other than the two endpoints of $X$.
	
	For a fixed complete positive integer $t$, put
	\[
	\Lambda_n^{(t)}=t\Lambda_n,\qquad
	D_n^{(t)}(u)=\sum_{\lambda\in\Lambda_n^{(t)}}
	e^{2\pi i\lambda u}.
	\]
	For $f\in L^1(\mu)$, define
	\begin{equation}\label{scaledsums}
		\begin{split}
			S_n^{(t)}f(x)
			&=
			\sum_{\lambda\in\Lambda_n^{(t)}}
			\left(\int_Xf(y)e^{-2\pi i\lambda y}\,d\mu(y)\right)
			e^{2\pi i\lambda x}\\
			&=
			\int_XD_n^{(t)}(x-y)f(y)\,d\mu(y).
		\end{split}
	\end{equation}
	Let $m_t=2t-1$, and define
	\begin{equation}\label{scaledperiodicset}
		\mathcal P_{N,t}
		=
		\left\{
		\frac{\sum_{j=1}^ra_jN^{r-j}}{N^r-1}:
		\begin{array}{l}
			r\ge m_t+1,\quad a_j\in\{0,N/2\},\\
			a_{r-m_t+1}=\cdots=a_r,\\
			\{a_1,\ldots,a_r\}=\{0,N/2\}
		\end{array}
		\right\}.
	\end{equation}
	Thus $\mathcal P_{N,t}\subset\mathcal P_N$ consists of the
	nonendpoint periodic points that admit a coding period ending
	with at least $m_t$ identical digits.
	When $t=1$, we have $m_1=1$, so this terminal condition is
	automatic and $\mathcal P_{N,1}=\mathcal P_N$.
	The divergence theorem applies to every complete integer dilation, with the finite levels specified above.
	
	\begin{theorem}\label{family}
		Assume \eqref{familysetup}, and let $t\ge1$ be a complete
		integer. For every $x\in\mathcal P_{N,t}$, there exists
		$A_{N,t,x}>0$ such that, for every coding period $r$ of $x$,
		\begin{equation}\label{unbounded}
			\int_X|D_{rk}^{(t)}(x-y)|\,d\mu(y)
			\ge A_{N,t,x}k
			\qquad(k\ge1).
		\end{equation}
		The set $\mathcal P_{N,t}$ is countable and dense in $X$.
		There is a single $f\in C(X;\R)$ such that
		\[
		\limsup_{n\to\infty}|S_n^{(t)}f(x)|=\infty
		\qquad\text{for every }x\in\mathcal P_{N,t}.
		\]
		Indeed, the set of such real continuous functions contains
		a dense $G_\delta$ subset of $C(X;\R)$.
	\end{theorem}
	
	Since $\mu$ has no atoms, the countable set $\mathcal P_{N,t}$ has measure zero. The theorem gives a linear lower bound; it does not assert a matching upper bound for arbitrary $t$.

    In particular, for $N=4$ and $t=1$, the theorem applies
    at $2/15$ and $2/63$, whose coding periods are two and three,
    respectively. Further examples are given in
    Section~\ref{seckernel}.

	We record the sine-sum condition from \cite{AJL} in the present
	normalization. For a nonzero odd integer $\tau$, put
	\[
	\Gamma_{\tau,n}=\left\{\tau\sum_{j=0}^{n-1}N^j\varepsilon_j:
	\varepsilon_j\in\{0,1\}\right\},\qquad
	\Gamma_\tau=\bigcup_{n\ge0}\Gamma_{\tau,n},\quad
	\Gamma_{\tau,0}=\{0\}.
	\]
	With $R=q=N$, $b=N/2$, and all frequency signs equal to $1$,
    the sufficient condition in \cite[Theorems~1.1 and~1.2]{AJL}
    takes the form
	\begin{equation}\label{AJLcondition}
		a=\frac{|\tau|\pi}{2(N-1)}<\frac\pi2,
		\qquad \sum_{d\ge1}\sin(aN^{1-d})<1.
	\end{equation}
	At $\tau=N-1$, we have
	\[
	a=\frac\pi2,\qquad
	\sum_{d\ge1}\sin(aN^{1-d})
	=1+\sum_{d\ge2}\sin\left(\frac\pi2N^{1-d}\right)>1.
	\]
	At this value, $\Gamma_{N-1}$ is incomplete.
	The canonical spectrum contains both branches:
	\begin{equation}\label{endpointsplitintro}
		\Lambda=\Lambda_N=\Gamma_{N-1}\mathbin{\dot\cup}(-1-\Gamma_{N-1}),\qquad \Gamma_{N-1}=(N-1)\mathcal G_N.
	\end{equation}
	The divergence assertion for this spectrum follows from
    the kernel lower bound \eqref{unbounded}. Failure of the
    sufficient condition \eqref{AJLcondition} alone would not
    imply divergence.
	
	For example, when $N=4$ and $\tau=1$, the estimate
	\[
	\sum_{d\ge1}\sin\left(\frac\pi6\,4^{1-d}\right)
	\le\frac\pi6\sum_{d\ge1}4^{1-d}
	=\frac{2\pi}{9}<1
	\]
	places the standard spectrum $\Gamma_0$ in the convergence range
	of \cite{AJL}. For the same measure, Theorem~\ref{family} with
	$t=1$ gives unbounded sums for the canonical spectrum
	\eqref{endpointsplitintro} at every point of $\mathcal P_4$.
	
    For $f\in L^1(\mu)$ and $s,u>0$, define the truncated Poisson and heat sums by
	\begin{equation}\label{truncatedintro}
		\begin{split}
			P_{n,s}^{\mathrm{tr},(t)}f(x)
			&=
			\sum_{\lambda\in\Lambda_n^{(t)}}
			e^{-s|\lambda|}\widehat f(\lambda)e^{2\pi i\lambda x},\\
			H_{n,u}^{\mathrm{tr},(t)}f(x)
			&=
			\sum_{\lambda\in\Lambda_n^{(t)}}
			e^{-u\lambda^2}\widehat f(\lambda)e^{2\pi i\lambda x}.
		\end{split}
	\end{equation}
	The frequency multipliers are those used in \cite{Stein,AJL},
	but these sums retain the sharp cutoff $\Lambda_n^{(t)}$.
	
	\begin{corollary}\label{regularization}
		Assume \eqref{familysetup}, and let $t\ge1$ be complete.
		Set
		\[
		s_n=\frac{1}{t(2N)^n},\qquad
		u_n=\frac{1}{t^2(2N^2)^n}.
		\]
		Every real continuous function satisfying the simultaneous
		divergence conclusion of Theorem~\ref{family} also satisfies
		\[
		\limsup_{n\to\infty}
		|P_{n,s_n}^{\mathrm{tr},(t)}f(x)|
		=
		\limsup_{n\to\infty}
		|H_{n,u_n}^{\mathrm{tr},(t)}f(x)|
		=\infty
		\qquad(x\in\mathcal P_{N,t}).
		\]
		In particular, both divergence conclusions hold simultaneously for a residual set of functions in \(C(X;\mathbb R)\).
		Nevertheless, for every $f\in L^2(\mu)$,
		\[
		\|P_{n,s_n}^{\mathrm{tr},(t)}f-f\|_2\longrightarrow0,
		\qquad
		\|H_{n,u_n}^{\mathrm{tr},(t)}f-f\|_2\longrightarrow0.
		\]
	\end{corollary}
	
	At these scales, the differences between the regularization operators and the Dirichlet partial-sum operators are uniformly bounded on $C(X)$; see Lemma~\ref{regularizationbounds}. This proves the pointwise
    assertion. The estimate concerns the finite levels only.

	The paper is organized as follows.
	Section~\ref{secarith} proves the finite arithmetic criterion and
	the completeness results for the two-seed family.
	The congruence criterion also yields complete powers of $N-1$
	and block-congruence families.
	Section~\ref{seckernel} establishes the Dirichlet-kernel lower
	bounds and the simultaneous divergence theorem.
	It then treats full Poisson and heat means and proves the
	finite-level regularization result.
	
	\section{Spectral eigenvalues}\label{secarith}
	We first establish the residue separation and periodicity needed
	for Proposition~\ref{mainarith}.
	The residue separation follows from the Hadamard condition;
	compare \cite{LW,KLW}.
	\begin{lemma}\label{residues}
		Assume \eqref{setup}. Then the digits in $dL$ are distinct modulo $N$. The sets $N\Lambda_n+\ell$, $\ell\in L$, are pairwise disjoint, and $\Lambda_n\subset d^{-1}\Z$.
	\end{lemma}
	\begin{proof}
		The matrix for $(N,B/d,dL)$ equals the original Hadamard matrix. If $d\ell\equiv d\ell'\pmod N$, since \(b/d\in\mathbb Z\) for every \(b\in B\), we have
		\[
		e^{2\pi i(b/d)(d\ell)/N}=e^{2\pi i(b/d)(d\ell')/N}.
		\]
		The corresponding columns would therefore be equal, contradicting unitarity when $\ell\ne\ell'$. The lattice assertion follows from \eqref{canonical} by induction. If $N\lambda+\ell=N\lambda'+\ell'$, multiplication by $d$ and reduction modulo $N$ give $d\ell\equiv d\ell'\pmod N$. Hence $\ell=\ell'$ and then $\lambda=\lambda'$.
	\end{proof}
	
	The residue separation in Lemma~\ref{residues} allows us to associate rational lattice points in \(K\) with vertices of finite cycles, as shown in the next lemma.
	\begin{lemma}\label{periodic}
		For $\gcd(t,N)=1$, every $x\in K\cap(td)^{-1}\Z$ has a purely periodic coding with digits in $L$. Its least coding period is at most $H_t$.
	\end{lemma}
	\begin{proof}
Let $E=td(K\cap(td)^{-1}\Z)\subset V_t$.
        If $k\in E$, write $k/(td)=(y+\ell)/N$ with
        $y\in K$ and $\ell\in L$. Then
        $j=tdy=Nk-td\ell\in E$, and
        $k=(j+td\ell)/N$. Thus every vertex in the graph on $E$
        has an incoming edge. There is at most one outgoing edge
        at each vertex: two admissible digits would satisfy
        $td(\ell-\ell')\equiv0\pmod N$, and
        Lemma~\ref{residues}, together with $\gcd(t,N)=1$,
        gives $\ell=\ell'$.
        Counting edges now shows that every vertex has exactly
        one incoming and one outgoing edge. Hence $E$ is a
        disjoint union of cycles.

        For a cycle $k_0,k_1,\ldots,k_r=k_0$, write
        $k_{j+1}=(k_j+td\ell_j)/N$. Iteration gives
        \[
        (N^r-1)k_0=td\sum_{j=0}^{r-1}\ell_jN^j,
        \qquad
        \frac{k_0}{td}=
        \frac{\sum_{j=0}^{r-1}\ell_jN^j}{N^r-1}.
        \]
        The last expression has the purely periodic coding
        $\overline{\ell_{r-1}\cdots\ell_0}$.
        Taking the simple cycle through $k_0$ gives
        $r\le\#E\le H_t$.
	\end{proof}
	
	\begin{remark}\label{denomremark}
		The reduced denominator of every $x\in K\cap(td)^{-1}\Z$
        divides $N^r-1$ for some $r$, and is therefore coprime
        to $N$. No coprimality assumption on $d$ and $N$ is needed.
	\end{remark}
	
	Taking $t=1$ in Lemma~\ref{periodic}, every $x\in C$ has a successor $y=(x+\ell)/N\in C$. Thus $-x=N(-y)+\ell$, proving $\Lambda_0\subset\Lambda_1$; recursion gives $\Lambda_n\subset\Lambda_{n+1}$. More explicitly,
	\begin{equation}\label{finitelevel}
		\Lambda_n=N^n\Lambda_0+\sum_{j=0}^{n-1}N^jL\qquad(n\ge0),
	\end{equation}
	where the sum is a Minkowski sum and is $\{0\}$ for $n=0$.
	
	The finite graph criterion follows from these two lemmas and Wang's rational-lattice criterion \cite{Wang}.
	
	\begin{proof}[Proof of Proposition~\ref{mainarith}]
        Lemma~\ref{residues} and $\gcd(t,N)=1$ give uniqueness
        of the digit in \eqref{map}. By Lemma~\ref{periodic},
        every point of $td(K\cap(td)^{-1}\Z)$ is a cycle vertex.
        Conversely, if $k_0,\ldots,k_r=k_0$ is a cycle, then
        \[
        \frac{k_0}{td}
        =\frac{\sum_{j=0}^{r-1}\ell_jN^j}{N^r-1}\in K,
        \]
        by periodic repetition of the block
        $\ell_{r-1}\cdots\ell_0$. This proves \eqref{cycleid}.

        For $t>1$, the equivalence of (1) and (2) follows from
        \cite[Proposition~3.1]{Wang}; for $t=1$, both hold
        by the canonical spectrum theorem. Since
        $K\cap d^{-1}\Z\subset K\cap(td)^{-1}\Z$,
        identity \eqref{cycleid} also gives
        \[
        \text{(2)}
        \quad\Longleftrightarrow\quad
        dx\in\Z\ \text{for every }x\in K\cap(td)^{-1}\Z
        \quad\Longleftrightarrow\quad\text{(3)}.
        \]

        Suppose (2) holds and let \(S\) be the integer associated with a digit word of length
        $r\le H_t$ satisfying $(N^r-1)\mid tdS$.
        Then $x=S/(N^r-1)\in K\cap(td)^{-1}\Z$.
        Condition (2) gives $dx\in\Z$, which is (4).
        Conversely, let $x\in K\cap(td)^{-1}\Z$.
        Lemma~\ref{periodic} gives
        \[
        x=\frac{S}{N^r-1},\qquad
        S=\sum_{j=0}^{r-1}\ell_jN^j,\quad
        \ell_j\in L,\quad 1\le r\le H_t.
        \]
        Since $tdx\in\Z$, condition (4) implies $dx\in\Z$.
        Thus (2) follows. Finally, an interval of length
        $td(\beta-\alpha)$ contains at most
        $\lfloor td(\beta-\alpha)\rfloor+1$ integers.
    \end{proof}
	
	\begin{remark}
		The set $\mathcal C_t$ can be found by following each
        unclassified orbit until the map is undefined, a classified
        vertex is reached, or a vertex repeats. In the last case,
        the repeated segment is a cycle; all preceding vertices
        are transient. Checking all digits at each vertex requires
        $O(mH_t)$ arithmetic operations, using integers only.
        For general digit sets, reduction modulo $t$ can identify
        distinct vertices of $V_t$, so the word lengths in
        \eqref{wordtest} cannot in general be replaced by
        $\ord_t(N)$.
	\end{remark}
	
	\begin{example}\label{signedexample}
	Take $(N,B,L)=(6,\{0,1,2\},\{-2,0,2\})$. Its Hadamard matrix is a permutation of the $3\times3$ Fourier matrix, since $e^{2\pi i b\ell/6}$ runs through the cubic roots of unity. Here $d=1$ and $K\subset[-2/5,2/5]$, so $C=\{0\}$. For $t=5$, the finite graph in Proposition~\ref{mainarith} has vertex set
	\[
	V_5=\{-2,-1,0,1,2\},\qquad F_5(k)=(k+5\ell)/6.
	\]
	The vertices $-2,0,2$ are fixed, using $\ell=-2,0,2$, respectively. The vertices $\pm1$ have no image, since $k+5\ell$ is odd. Thus $\mathcal C_5=\{-2,0,2\}$ and $5$ is incomplete. One nonzero obstruction is $2/5=\sum_{j\ge1}2/6^j$. Thus the incompleteness is detected by a graph with five
    vertices. Here the graph criterion applies to a three-digit system with signed frequency digits.
	\end{example}
	
	For the two-seed family, the general graph test reduces to a
	single word length. The following elementary fact about rational base expansions will be used.
	\begin{lemma}\label{standarddigits}
		If $A\subset\{0,\ldots,N-1\}$ and a rational $x\in K(N,A)\cap(0,1)$ has reduced denominator coprime to $N$, its base-$N$ expansion is unique and purely periodic. If that denominator divides an integer $t>1$ with $\gcd(t,N)=1$, its least digit period divides $\ord_t(N)=\min\{r\ge1:N^r\equiv1\pmod t\}$.
	\end{lemma}
	\begin{proof}
		Write $x=a/q$ in lowest terms, with $0<a<q$ and $\gcd(q,N)=1$. A terminating expansion would give $x=c/N^j$ for some integer c, forcing $q\mid N^j$, a contradiction. To check uniqueness, suppose two expansions first differ at position $j$, with digits $u_j>v_j$. The equality of their values implies
		\[
		(u_j-v_j)N^{-j}=\sum_{k>j}(v_k-u_k)N^{-k}
		\le\sum_{k>j}(N-1)N^{-k}=N^{-j}.
		\]
		Equality forces $u_j-v_j=1$, all subsequent $u_k=0$, and all subsequent $v_k=N-1$. One expansion would terminate, which has already been excluded.
		
		Long division is described by residues $a_0=a$ and
		\[
		Na_{j-1}=q\varepsilon_j+a_j,\quad 0\le\varepsilon_j\le N-1,
		\quad0\le a_j<q.
		\]
		The residues satisfy $a_j\equiv N^ja\pmod q$ and never vanish. Multiplication by $N$ is invertible modulo $q$. Since $a$ is invertible modulo $q$, the first return to $a$ occurs after $\ord_q(N)$ steps. The digits are consequently purely periodic. If $q\mid t$, then $N^{\ord_t(N)}\equiv1\pmod q$, so $\ord_q(N)\mid\ord_t(N)$. Finally $x\in K(N,A)$ already supplies an expansion using only digits in $A$; uniqueness identifies it with this standard expansion.
	\end{proof}
	
	Combining Proposition~\ref{mainarith} with
	Lemma~\ref{standarddigits} gives the following test.
	\begin{proposition}\label{endpointtest}
		Assume \eqref{familysetup}, and let $t>1$ be coprime to $N$. Set $h=\ord_t(N)$ and
		\[
		W_h=\left\{\sum_{j=0}^{h-1}\ell_jN^j:\ell_j\in\{0,N-1\}\right\}.
		\]
		Then $t$ is complete if and only if
		\begin{equation}\label{singlelength}
			W_h\cap\frac{N^h-1}{t}\Z=\{0,N^h-1\}.
		\end{equation}
	\end{proposition}
	\begin{proof}
		By Remark~\ref{denomremark}, a point of $K\cap(td)^{-1}\Z$ has reduced denominator coprime to $N$. Every prime divisor of $d$ divides $N$; after reduction its denominator therefore divides $t$. Hence
		\begin{equation}\label{denomelimination}
			K\cap(td)^{-1}\Z=K\cap t^{-1}\Z.
		\end{equation}
		Every nonendpoint point of the latter set has the unique periodic digit expansion of Lemma~\ref{standarddigits}, with period dividing $h$. Repeating its word gives $x=S/(N^h-1)$ for $S\in W_h$. Conversely every such word gives a point of $K$, and the divisibility in \eqref{singlelength} is precisely $tx\in\Z$. Proposition~\ref{mainarith} now proves the result.
	\end{proof}
	
	The first-level gap of $K$, together with the lattice criterion, yields the sufficient congruence condition of Theorem~\ref{smallcongruence}.
	
	\begin{proof}[Proof of Theorem~\ref{smallcongruence}]
		Put $K=K(N,\{0,N-1\})$. By Proposition~\ref{mainarith} and \eqref{denomelimination}, it suffices to show that
		\[
		K\cap t^{-1}\Z=\{0,1\}.
		\]
		Suppose otherwise, and set
		\[
		F=K\cap t^{-1}\Z\cap(0,1).
		\]
		Then $F$ is a nonempty finite set. Since $K$ has digits $0,N-1$ and $\gcd(t,N)=1$, the map $x\mapsto\{Nx\}$ preserves $F$, where $\{y\}$ denotes the fractional part of $y$. The identity $1-K=K$ also shows that $x\mapsto1-x$ preserves $F$. The congruence assumption implies $\gcd(a,t)=1$. Consequently, $ax\notin\Z$ for every $x\in F$, and
		\[
		\{ax\}=\{N^jx\}\quad\text{or}\quad
		\{ax\}=1-\{N^jx\},
		\]
		according to the sign in the congruence. Thus $x\in F$ implies $\{ax\}\in F$.
		
		Now
		\[
		K\subset\left[0,\frac1N\right]\cup
		\left[\frac{N-1}{N},1\right].
		\]
		Neither $1/N$ nor $(N-1)/N$ belongs to $t^{-1}\Z$, since $\gcd(t,N)=1$. By the symmetry $1-F=F$, the set $F\cap(0,1/N)$ is nonempty. Let
		\[
		x_*=\max\bigl(F\cap(0,1/N)\bigr).
		\]
		Since $2\le a\le N-1$, we have
		\[
		0<ax_*<\frac{N-1}{N}<1.
		\]
		It follows that $ax_*=\{ax_*\}\in F$. The first-level gap of $K$ and the exclusion of $1/N$ give $ax_*<1/N$. But $a\ge2$ implies $ax_*>x_*$, contradicting the maximality of $x_*$. Therefore $F$ is empty, and $t$ is complete.
	\end{proof}
	
	The congruence condition yields all powers of $N-1$.

	\begin{corollary}\label{endpointpowers}
			In \eqref{familysetup}, every $(N-1)^k$, $k\ge0$, is complete.
	\end{corollary}
	
	\begin{proof}
        The case $k=0$ is immediate. Let $k\ge1$ and put
        $M=N-1$ and $t=M^k$.
        We first compute the multiplicative order of $N$ modulo $t$.
        Write
        \[
        M=\prod_{i=1}^{s}p_i^{e_i},
        \]
        where the $p_i$ are distinct odd primes and $e_i\ge1$.
        For a prime $p$ and a positive integer $m$, let
        \[
        v_p(m)=\max\{k\in\mathbb Z_{\ge0}:p^k\mid m\}
        \]
        denote the $p$-adic valuation of $m$.
        Since $M=N-1$ is odd, for every positive integer $r$ the lifting-the-exponent lemma
        \cite[Lemma~3(1)]{Tringali} gives
        \[
        v_{p_i}(N^r-1)
        =v_{p_i}(N-1)+v_{p_i}(r)
        =e_i+v_{p_i}(r).
        \]
        Consequently,
        \[
        \begin{aligned}
        	N^r\equiv1\pmod{M^k}
        	&\iff v_{p_i}(r)\ge(k-1)e_i
        	\quad\text{for every }1\le i\le s\\
        	&\iff M^{k-1}\mid r.
        \end{aligned}
        \]
        Thus
        \[
        \ord_t(N)=M^{k-1}.
        \]
        Define
        \[
        \langle N\rangle
        =\{N^j\bmod M^k:j=0,1,2,\ldots\}
        \subset(\Z/M^k\Z)^\times.
        \]
        Since $N\equiv1\pmod M$, this subgroup is contained in
        \[
        U=\{u\in(\Z/M^k\Z)^\times:u\equiv1\pmod M\}.
        \]
        The elements of $U$ are precisely
        \[
        1+Mq\pmod{M^k},\qquad 0\le q<M^{k-1}.
        \]
        Indeed, each $1+Mq$ is coprime to $t$, and
        \[
        1+Mq\equiv1+Mq'\pmod {M^{k}}
        \quad\Longleftrightarrow\quad
        q\equiv q'\pmod{M^{k-1}}.
        \]
        Hence $|U|=M^{k-1}$.
        Both sets have $M^{k-1}$ elements, so $\langle N\rangle=U$.
        As $1-M=-(N-2)$ belongs to $U$, there exists $j\ge0$ such that
        \[
        N^j\equiv-(N-2)\pmod t.
        \]
Theorem~\ref{smallcongruence} therefore applies and shows
        that \((N-1)^k\) is complete for
        \((\mu_N,\Lambda_N)\).
    \end{proof}

	When $N$ is a proper integer power, Theorem~\ref{smallcongruence}
	also gives a block-congruence condition.

	\begin{corollary}\label{congruence}
		In \eqref{familysetup}, suppose $N=b^s$, where $b\ge2$
		is even and $s\ge2$ is an integer. If
		\[
		b^n\equiv1\pmod t\quad\hbox{or}\quad b^n\equiv-1\pmod t
		\]
		for some positive integer $n$ with $s\nmid n$, then the
		positive integer $t$ is complete. In particular, $(b+1)^k$
		is complete whenever $k\ge1$ and $s\nmid(b+1)^{k-1}$.
		All powers $(b+1)^k$, $k\ge0$, are complete if $s$ has a
		prime factor not dividing $b+1$, and hence whenever $s$
		is even.
	\end{corollary}
	
	\begin{proof}
		The case $t=1$ is immediate. Otherwise the congruence
		implies $\gcd(t,b)=1$, hence $\gcd(t,N)=1$.
		Put $g=\gcd(s,n)$. Since $s\nmid n$, we have $1\le g<s$.
		By B\'ezout's identity, there exist integers $u,v$ such that
		\[
		g=us+vn.
		\]
		As $b$ is invertible modulo $t$, the assumed congruence gives
		\[
		b^g\equiv N^u(\pm1)^v\pmod t.
		\]
		Choose $j\ge0$ with $j\equiv u\pmod{\ord_t(N)}$. Then
		\[
		N^j\equiv\pm b^g\pmod t.
		\]
		Since
		\[
		2\le b^g\le b^{s-1}<N,
		\]
		Theorem~\ref{smallcongruence} shows that $t$
		is complete.
		
		Put $M=b+1$, which is odd. We claim
		\begin{equation}\label{powercongruence}
			b^{M^{k-1}}\equiv-1\pmod{M^k}\qquad(k\ge1).
		\end{equation}
		For $k=1$ this is $b\equiv-1\pmod M$.
		If $u=b^{M^{k-1}}=-1+M^kv$, then
		\[
		u^M=(-1+M^kv)^M
		=-1+M^{k+1}v+
		\sum_{j=2}^{M}\binom Mj(-1)^{M-j}M^{kj}v^j.
		\]
		Each term in the sum is divisible by $M^{k+1}$ because
		$kj\ge2k\ge k+1$. Since $u^M=b^{M^k}$, this proves
		\eqref{powercongruence} by induction.
		
		The first part applies with $t=M^k$ and $n=M^{k-1}$
		whenever $s\nmid M^{k-1}$. If a prime factor of $s$
		does not divide $M$, this holds for every $k\ge1$;
		the case $k=0$ is immediate. In particular, it holds
		when $s$ is even, since $M$ is odd.
	\end{proof}
	
	For the quarter-Cantor measure, the preceding results take the
	following form.
	\begin{corollary}\label{quarterarith}
		For $(4,\{0,2\},\{0,3\})$, let $\Lambda_0=\{0,-1\}$ and $\Lambda_{n+1}=4\Lambda_n+\{0,3\}$. For any odd $t>1$, put $h=\ord_t(4)$ and $W_h=\{\sum_{j=0}^{h-1}\ell_j4^j:\ell_j\in\{0,3\}\}$. Then
		\[
		t\Lambda\text{ is a spectrum}\quad\Longleftrightarrow\quad
		W_h\cap\frac{4^h-1}{t}\Z=\{0,4^h-1\}.
		\]
		If $2^n\equiv\pm1\pmod t$ for some positive odd $n$, then $t$ is complete. Every $3^k$, $k\ge0$, is complete.
	\end{corollary}
	\begin{proof}
		Set $N=4$ in Proposition~\ref{endpointtest} and $(b,s)=(2,2)$ in Corollary~\ref{congruence}. The case $t=1$ follows from the canonical construction.
	\end{proof}
	
	\begin{example}
		For $t=3$, $h=1$ and $W_1=\{0,3\}$, so the criterion holds.
		For $t=5$, $h=2$ and $W_2=\{0,3,12,15\}$.
		The interior word $3$ is divisible by $(4^2-1)/5=3$, so $5$
		is incomplete. For $t=7$, $h=3$, and the interior elements of
		$W_3$ are $3,12,15,48,51,60$.
		None is divisible by $(4^3-1)/7=9$, so $7$ is complete.
		These examples also illustrate the dependence on the chosen
		spectrum. For the standard spectrum $\Gamma_0$ in
		\eqref{standardquarter}, $3$ is incomplete and $5$ is complete
		\cite{DH}. For the canonical spectrum considered here, $3$ is
		complete and $5$ is incomplete.
		In particular, $3\Gamma_0$ omits the cycle frequency $-1$,
		which belongs to $\Lambda_4$.
	\end{example}
	
	\begin{example}\label{nonsquare}
		For $(N,B,L)=(8,\{0,4\},\{0,7\})$, write $N=2^3$. For every $k\ge1$,
		\[
		2^{\,2\cdot5^{k-1}}=4^{5^{k-1}}\equiv-1\pmod{5^k}.
		\]
		The induction proving \eqref{powercongruence}, applied to $4$ and $5$, proves this congruence. Since $3\nmid2\cdot5^{k-1}$, every $5^k$ is complete by Corollary~\ref{congruence}.
		
		The conclusion that all $(b+1)^k$ are complete cannot be asserted without the restriction on the block length. In the same example $9$ is incomplete: the period-two word gives
		\[
		\frac19=\frac7{8^2-1}=0.\overline{07}_{\,(8)}\in K(8,\{0,7\}).
		\]
		This point is in $(9d)^{-1}\Z$ but not $d^{-1}\Z$, where $d=4$. The exponent supplied by \eqref{powercongruence} for $b=2$, $k=2$ is $n=3$, which is divisible by the block length $s=3$, so the hypothesis of Corollary~\ref{congruence} is not satisfied.
	\end{example}
	
	The preceding congruence tests assume coprimality with $N$.
	We finish this section by proving that odd factors supported
	on the prime divisors of $N$ preserve completeness.

	\begin{proof}[Proof of Theorem~\ref{oddfactorclosure}]
        Recall that $d=N/2$ and $C=K\cap d^{-1}\Z=\{0,1\}$.
        The self-similar identity for $\mu$ gives
        \[
        \widehat\mu(\xi)
        =\frac{1+e^{-\pi i\xi}}2\widehat\mu(\xi/N).
        \]
        Hence $\widehat\mu$ vanishes at every odd integer.
        If $t$ were even, then $1-t\lambda$ would be odd for
        every $\lambda\in\Lambda\subset\Z$. Thus $e_1$ would
        be orthogonal to $E(t\Lambda)$, contrary to completeness.
        Therefore $t$ is odd.

        For every positive odd integer $u$, the triple $(N,B,uL)$
        is Hadamard and $K(N,uL)=uK$. By the canonical construction
        in \eqref{canonical}, its seed is
        \[
        -\bigl(uK\cap d^{-1}\Z\bigr)
        =-u\bigl(K\cap(ud)^{-1}\Z\bigr).
        \]
        Let $\Gamma_u$ be the spectrum generated from this seed.
        Since $\{0,1\}\subset K\cap(ud)^{-1}\Z$, we have
        $u\Lambda\subset\Gamma_u$.
        If $x\in K\cap(ud)^{-1}\Z\cap(0,1)$, then
        $-ux\in\Gamma_u\setminus u\Lambda$, because $u\Lambda\subset u\Z$ and $0<x<1$ implies $-ux\notin u\Z$.
        If $K\cap(ud)^{-1}\Z=C$, the generating rules instead
        give $u\Lambda=\Gamma_u$.
        This is the argument underlying Wang's criterion
        \cite[Proposition 3.1]{Wang}; here oddness of $u$ is sufficient.
        We have therefore proved
        \[
        u\text{ is complete}
        \quad\Longleftrightarrow\quad
        K\cap(ud)^{-1}\Z=C.
        \]

        Put $u=tp$ and
        $E=K\cap(ud)^{-1}\Z$. Deleting the first digit defines
        \[
        T(x)=Nx-\ell(x),\qquad
        \ell(x)=
        \begin{cases}
        0,&x\in K\cap[0,1/N],\\
        N-1,&x\in K\cap[(N-1)/N,1].
        \end{cases}
        \]
        The two intervals are disjoint and $T(E)\subset E$.
        If $T(x)=T(y)$ with $\ell(x)\ne\ell(y)$, then
        \[
        ud(x-y)=\pm\frac{ud(N-1)}N
        =\pm\frac{u(N-1)}2,
        \]
        which is impossible: the left-hand side is an integer
        and the right-hand side is not. Thus $T$ is injective
        and permutes the finite set $E$.

        Every $x\in E$ is therefore periodic under $T$.
        If $T^r(x)=x$, iteration yields
        \[
        x=\frac{\sum_{j=0}^{r-1}\ell(T^jx)N^{r-1-j}}{N^r-1}.
        \]
        Its reduced denominator $q$ is coprime to $N$.
        Since $q\mid tpd$ and every prime divisor of $pd$
        divides $N$, it follows that $q\mid t$. Consequently,
        \[
        K\cap(ud)^{-1}\Z\subset K\cap t^{-1}\Z
        \subset K\cap(td)^{-1}\Z.
        \]
        The reverse inclusion follows from $t\mid u$.
        Completeness of $t$ now gives
        $K\cap(ud)^{-1}\Z=K\cap(td)^{-1}\Z=C$, so $u$ is complete.
    \end{proof}
	
	\section{Fourier divergence and smooth summation}\label{seckernel}
	\subsection{Dirichlet kernels}
	
	Throughout this subsection, $t\ge1$ is a fixed complete integer. The integer $t$ is odd, and
	\[
	K\cap t^{-1}\Z=\{0,1\}.
	\]
	We retain the measure $\mu$, its support $X$, and the digit sets
	$B,L$ from \eqref{familysetup}, and use the scaled levels and
	partial sums in \eqref{scaledsums}. Put
	\[
	K=K(N,L),\qquad
	M=\frac{N}{2(N-1)},\qquad J=[-M,M].
	\]
	Recall that $\Lambda\subset\Z$ and $\Lambda_0=\{0,-1\}$.
	
	Write
	\[
	m_{tL}(u)=\frac12\left(1+e^{2\pi it(N-1)u}\right).
	\]
	Following the transfer-operator construction in \cite{DHS},
	for $a\in B$ define a positive operator on $C(J)$ by
	\begin{equation}\label{Ta}
		(T_a^{(t)}g)(u)
		=
		\sum_{b\in B}
		\left|m_{tL}\left(\frac{u+a-b}{N}\right)\right|
		g\left(\frac{u+a-b}{N}\right).
	\end{equation}
	All arguments belong to $J$, since $(M+N/2)/N=M$.
	Thus $T_a^{(t)}$ is a bounded positive operator on $C(J)$.
	
	\begin{lemma}\label{kernelrecursion}
		For $n\ge0$,
		\begin{equation}\label{Drecursion}
			D_{n+1}^{(t)}(u)
			=2m_{tL}(u)D_n^{(t)}(Nu),
			\qquad
			D_n^{(t)}(u+d)=D_n^{(t)}(u).
		\end{equation}
		For $z\in X=\supp\mu$, $g\in C(J)$ and $\tau_b(x)=(x+b)/N$, let
		\[
		B_n^{(t)}(z,g)
		=
		\int_X|D_n^{(t)}(z-y)|g(z-y)\,d\mu(y).
		\]
		Then
		\begin{equation}\label{Brecursion}
			B_{n+1}^{(t)}(\tau_a z,g)
			=B_n^{(t)}(z,T_a^{(t)}g)
			\qquad(a\in B).
		\end{equation}
	\end{lemma}
	
	\begin{proof}
		Scaling the disjoint recursion for $\Lambda_n$ gives
		\[
		\Lambda_{n+1}^{(t)}
		=N\Lambda_n^{(t)}+tL,
		\]
		proving the first identity in \eqref{Drecursion}.
		The second follows from $d\Lambda_n^{(t)}\subset\Z$.
		
		In the invariance identity for $\mu$, substitute
		$y=\tau_bv$.
		Since $a-b\in d\Z$, periodicity gives
		\[
		D_n^{(t)}(z-v+a-b)=D_n^{(t)}(z-v).
		\]
		Applying the self-similarity identity
		$$ \int_X F(y)\,d\mu(y) =\frac12\sum_{b\in B} \int_XF(\tau_b(v))\,d\mu(v), $$
		we obtain
		\begin{align*}
			B_{n+1}^{(t)}(\tau_a z,g)
			&=
			\frac12\sum_{b\in B}
			\int_X
			\left|
			D_{n+1}^{(t)}\left(\frac{z-v+a-b}{N}\right)
			\right|
			g\left(\frac{z-v+a-b}{N}\right)\,d\mu(v)\\
			&=
			\int_X|D_n^{(t)}(z-v)|
			\sum_{b\in B}
			\left|m_{tL}\left(\frac{z-v+a-b}{N}\right)\right|
			g\left(\frac{z-v+a-b}{N}\right)\,d\mu(v)\\
			&=
			B_n^{(t)}(z,T_a^{(t)}g).
		\end{align*}
		
	\end{proof}
	
	Fix a word $a_1,\ldots,a_r\in B$ and its periodic point
	\[
	x_*=(\tau_{a_1}\circ\cdots\circ\tau_{a_r})(x_*)\in X.
	\]
	Let
	\[
	I=x_*-\operatorname{conv}X,\qquad
	P=T_{a_r}^{(t)}\cdots T_{a_1}^{(t)}.
	\]
	A branch of $P$ has terminal argument
	\[
	\Phi_{\mathbf b}(u)
	=
	N^{-r}\left(
	u+\sum_{j=1}^rN^{r-j}(a_j-b_j)
	\right).
	\]
	The fixed-point equation is
	\[
	(N^r-1)x_*=\sum_{j=1}^rN^{r-j}a_j.
	\]
	Therefore
	\[
	\Phi_{\mathbf b}(x_*-y)
	=
	x_*-(\tau_{b_1}\circ\cdots\circ\tau_{b_r})(y)
	\in I
	\qquad(y\in\operatorname{conv}X).
	\]
	Each terminal argument lies in $I$. Hence the restriction
    of the product to $I$ depends only on the values of $g$ on $I$,
    and $P$ defines a bounded positive operator on $C(I)$.
	Iterating \eqref{Brecursion} over one full coding period gives the block operator $P$. Repeating this period $k$ times yields
	\begin{equation}\label{blockidentity}
		B_{rk}^{(t)}(x_*,1)
		=B_0^{(t)}(x_*,P^k1)
	\end{equation}
	
	The kernel lower bound follows from a positive drift for the block operator $P$; compare \cite{DHS}.
	
	\begin{theorem}\label{transfer}
		With the notation above, suppose that $q\in C(I;\R)$,
		$q\ge0$, and $\eta>0$ satisfy
		\begin{equation}\label{drift}
			Pq\ge q,\qquad P1\ge1+\eta q
			\quad\hbox{on }I,
			\qquad
			\gamma=
			\int_X|D_0^{(t)}(x_*-y)|q(x_*-y)\,d\mu(y)>0.
		\end{equation}
		Then, for $k\ge1$,
		\[
		\int_X|D_{rk}^{(t)}(x_*-y)|\,d\mu(y)
		\ge k\eta\gamma.
		\]
		Moreover, some $f\in C(X;\R)$ satisfies
		\[
		\limsup_{k\to\infty}|S_{rk}^{(t)}f(x_*)|=\infty.
		\]
	\end{theorem}
	
	\begin{proof}
		Positivity and \eqref{drift} give, by induction,
        \[
        P^k1\ge1+k\eta q\qquad(k\ge0).
        \]
        Indeed, applying $P$ to this inequality gives
        $P^{k+1}1\ge P1+k\eta Pq\ge1+(k+1)\eta q$.
        The kernel lower bound follows from \eqref{blockidentity}.

        Let $U_kf=S_{rk}^{(t)}f(x_*)$. On $C(X;\mathbb C)$,
        \[
        \|U_k\|_{\mathbb C}
        =\int_X|D_{rk}^{(t)}(x_*-y)|\,d\mu(y).
        \]
        To verify equality, set
        \[
        f_\varepsilon(y)=\frac{\overline{D_{rk}^{(t)}(x_*-y)}}{|D_{rk}^{(t)}(x_*-y)|+\varepsilon}\in C(X;\mathbb C),\qquad \|f_\varepsilon\|_\infty\le1.
        \]
        Writing $a(y)=|D_{rk}^{(t)}(x_*-y)|$, we have
        \[
        U_kf_\varepsilon=\int_X\frac{a(y)^2}{a(y)+\varepsilon}\,d\mu(y)
        \ge\int_Xa(y)\,d\mu(y)-\varepsilon,
        \]
        because $a^2/(a+\varepsilon)\ge a-\varepsilon$ and $\mu(X)=1$. Letting $\varepsilon\downarrow0$ proves the lower norm inequality. The reverse inequality follows from $|U_kf|\le\|f\|_\infty\int_Xa\,d\mu$.

        Denote by $\|U_k\|_{\mathbb R}$ the norm of its restriction
        to $C(X;\R)$, with values in $\mathbb C$. Writing $F=u+iv$ gives
        \[
        \tfrac12\|U_k\|_{\mathbb C}
        \le\|U_k\|_{\mathbb R}
        \le\|U_k\|_{\mathbb C}.
        \]
        These norms are unbounded by the kernel lower bound.
        The uniform boundedness principle on the real Banach space
        $C(X;\R)$ therefore gives $f$ with
        $\sup_k|U_kf|=\infty$, as required.
	\end{proof}
	
	Set
	\[
	q_t(u)=|\sin(\pi tu)|,\qquad
	w_t(u)=
	\left|\cos\frac{\pi t(N-1)u}{N}\right|
	+
	\left|\sin\frac{\pi t(N-1)u}{N}\right|.
	\]
	Since $t$ is odd, direct computation gives
	\begin{equation}\label{scaledtrig}
		T_a^{(t)}1=w_t\ge1,\qquad
		T_a^{(t)}q_t\ge q_t
		\qquad(a\in B,\ u\in J).
	\end{equation}
	Indeed, put
	\[
	\theta=\frac{\pi tu}{N},\qquad A=(N-1)\theta.
	\]
	The two branches interchange the absolute sine and cosine factors,
	and hence
	\[
	\begin{aligned}
		T_a^{(t)}q_t(u)
		&=
		|\cos A|\,|\sin\theta|
		+
		|\sin A|\,|\cos\theta|\\
		&\ge|\sin(A+\theta)|
		=q_t(u).
	\end{aligned}
	\]
	
	The following lemma identifies the equality set for a constant block of transfer operators.

	\begin{lemma}\label{zeroblock}
		Put $m_t=2t-1$. For $b\in B$, let
		\[
		G_{t,b}=(T_b^{(t)})^{m_t}1.
		\]
		Then $G_{t,b}\ge w_t\ge1$ on $J$, and
		\begin{equation}\label{zeroblockeq}
			\{u\in(-M,M):G_{t,b}(u)=1\}=\{0\}.
		\end{equation}
	\end{lemma}
	\begin{proof}
		By \eqref{scaledtrig} and positivity, the sequence
		$(T_b^{(t)})^j1$ is pointwise nondecreasing.
		Since $m_t\ge1$, this gives $G_{t,b}\ge w_t\ge1$.
		
		We first consider $b=0$. We have
		\[
		w_t(u)=1
		\quad\Longleftrightarrow\quad
		u\in Z_t:=
		\left\{\frac{kM}{t}:k\in\Z,\ -t\le k\le t\right\}.
		\]
		At each point of $Z_t$, exactly one branch has nonzero
		weight, and that weight equals $1$. Its argument is
		\[
		\sigma_t(u)=\frac{u-\beta(u)}N,\qquad
		\beta\left(\frac{kM}{t}\right)
		=
		\begin{cases}
			0,&k\text{ even},\\
			N/2,&k\text{ odd}.
		\end{cases}
		\]
		An orbit can be continued as a critical orbit only as long as its successive states remain in \(Z_t\).
		
		Suppose that an orbit of $\sigma_t$ forms a cycle in
		$Z_t$, of length $\ell$. Writing its successive digits
		as $\beta_0,\ldots,\beta_{\ell-1}$ gives
		\[
		(N^\ell-1)u
		=-\sum_{j=0}^{\ell-1}\beta_jN^j.
		\]
		Since $\beta_j/M\in\{0,N-1\}$, we have
		\[
		-\frac uM
		=
		\frac{\displaystyle\sum_{j=0}^{\ell-1}
			(\beta_j/M)N^j}
		{N^\ell-1}
		\in K\cap t^{-1}\Z=\{0,1\},
		\]
		Hence, the only cycles are the
		fixed points $0$ and $-M$.
		
		The possible predecessors of a point $v$ are $Nv$
		and $Nv+N/2$. Since $N/2=(N-1)M$ and $N/2>M$, it follows
		that, within $J$,
		\[
		\sigma_t^{-1}(0)=\{0\},\qquad
		\sigma_t^{-1}(-M)=\{-M\},\qquad
		\sigma_t^{-1}(M)=\varnothing.
		\]
		Thus an orbit starting in $(-M,M)\setminus\{0\}$
		cannot reach any of $0,-M,M$.
		
		Now suppose that $u\in(-M,M)\setminus\{0\}$ and
		$G_{t,0}(u)=1$. Since every iterate of $1$ is at least $1$, equality forces
        $w_t=1$ at each of the first $m_t$ states, indexed from
        $0$ to $m_t-1$. At each such state there is a unique
        branch of weight $1$. The preceding observations place
        all these states in
		\[
		Z_t\setminus\{-M,0,M\},
		\]
		which has $2t-2$ elements.
		For $t=1$ this set is empty, which is already a contradiction.
        For $t>1$, the $m_t=2t-1$ states cannot all be distinct.
        A repeated state gives a cycle other than $0$ or $-M$,
        again a contradiction.
		Therefore $G_{t,0}(u)>1$ for every such $u$.
		At $u=0$, the unique branch of nonzero weight fixes $0$ and has weight $1$, so $G_{t,0}(0)=1$.
		
		Finally, let $(\mathcal Rg)(u)=g(-u)$.
		Directly from the definition of the operators,
		\[
		T_{N/2}^{(t)}=\mathcal R T_0^{(t)}\mathcal R.
		\]
		Consequently,
		\[
		G_{t,N/2}(u)=G_{t,0}(-u),
		\]
		which proves \eqref{zeroblockeq} also for $b=N/2$.
	\end{proof}
	
	\begin{proof}[Proof of Theorem~\ref{family}: kernel growth]
		Fix $x\in\mathcal P_{N,t}$.
		Strong separation gives a unique $B$-coding.
        Let $r_0$ be its least period. The defining constant block
        has length $m_t$, so $r_0>m_t$; otherwise, the constant block would contain an entire minimal period, forcing the whole coding to be constant.
        Every coding period is a multiple of $r_0$. Consequently,
        all periods end at the same position in the least block,
        and their last $m_t$ digits agree with those in the
        period supplied by \eqref{scaledperiodicset}.
		
		Write such a period as $a_1,\ldots,a_r$, and put
		\[
		b=a_r,\qquad I_x=[x-M,x],\qquad
		P_{t,x}=T_{a_r}^{(t)}\cdots T_{a_1}^{(t)}.
		\]
		Since the final $m_t$ digits equal $b$,
		\[
		P_{t,x}
		=(T_b^{(t)})^{m_t}
		T_{a_{r-m_t}}^{(t)}\cdots T_{a_1}^{(t)}.
		\]
		Positivity and \eqref{scaledtrig} therefore give
		\[
		P_{t,x}1\ge G_{t,b},\qquad P_{t,x}q_t\ge q_t.
		\]
		
		Since $0<x<M$, we have $I_x\subset(-M,M)$.
		Lemma~\ref{zeroblock} gives
		\[
		G_{t,b}(u)-1>0\qquad(u\in I_x\setminus\{0\}).
		\]
		Moreover, $G_{t,b}\ge w_t$, and
		\[
		\lim_{u\to0}\frac{w_t(u)-1}{q_t(u)}
		=\frac{N-1}{N}>0.
		\]
		Thus $G_{t,b}-1\ge\eta_0q_t$ in a neighborhood of $0$
        for some $\eta_0>0$. On the compact remainder of $I_x$,
        $G_{t,b}-1$ has a positive minimum $\eta_1>0$. Since $q_t\le1$, then $G_{t,b}-1\ge\eta_1q_t$.
        Combining the two estimates gives $\eta_{N,t,x}=min\{\eta_0, \eta_1\}>0$ such that
		\[
		P_{t,x}1\ge G_{t,b}\ge1+\eta_{N,t,x}q_t
		\qquad\text{on }I_x.
		\]
		
		Finally,
		\[
		\begin{aligned}
			\gamma_{N,t,x}
			&=\int_X|D_0^{(t)}(x-y)|q_t(x-y)\,d\mu(y)\\
			&=\int_X|\sin(2\pi t(x-y))|\,d\mu(y)>0.
		\end{aligned}
		\]
		The zero set of the integrand in $X$ is finite.
        On the other hand, strong separation gives each level-$n$
        cylinder measure $2^{-n}$, so $\mu$ has no atoms.
        Hence the integral is strictly positive.
		Theorem~\ref{transfer} applies with
		$A_{N,t,x}=\eta_{N,t,x}\gamma_{N,t,x}>0$ and gives
		\[
		\int_X|D_{rk}^{(t)}(x-y)|\,d\mu(y)\ge A_{N,t,x}k
		\qquad(k\ge1),
		\]
		which proves \eqref{unbounded}.
	\end{proof}
	
	\begin{proof}[Proof of Theorem~\ref{family}:
        density and simultaneous divergence]
		The set $\mathcal P_{N,t}$ is countable because there
		are only countably many finite coding words.
		To prove density, fix $z\in X$ and a coding for $z$.
		For each $n$, retain its first $n$ digits and append
		the block
		\[
		(N/2,\underbrace{0,\ldots,0}_{m_t\text{ digits}}).
		\]
		The repeated word contains both digits and ends with $m_t$
        zeros, so it defines $x_n\in\mathcal P_{N,t}$.
		The first $n$ digits agree with those of $z$, so
		\[
		|x_n-z|\le MN^{-n}\longrightarrow0.
		\]
		
		For each $x\in\mathcal P_{N,t}$, choose one coding
		period $r_x$. On the real Banach space
		\[
		\mathcal B=C(X;\R),
		\]
		define
		\[
		U_{x,k}f=S_{r_xk}^{(t)}f(x).
		\]
		These operators are bounded and real-linear, with values in
        $\mathbb C$. Their norms are unbounded by \eqref{unbounded}
        and the real-complex norm comparison in the proof of
        Theorem~\ref{transfer}.
		
		For an integer $j\ge1$, put
		\[
		G_{x,j}
		=
		\bigcup_{k\ge1}
		\{f\in\mathcal B:|U_{x,k}f|>j\}.
		\]
		This set is open. If it were not dense, some ball
		$B(f_0,\varepsilon)$ would satisfy
		\[
		|U_{x,k}f|\le j
		\qquad
		(f\in B(f_0,\varepsilon),\ k\ge1).
		\]
		For $\|h\|_\infty\le1$, both $f_0$ and
		$f_0+(\varepsilon/2)h$ belong to this ball.
		By linearity and the triangle inequality, we obtain
		\[
		|U_{x,k}h|\le\frac{4j}{\varepsilon}
		\qquad(k\ge1),
		\]
		contradicting the unbounded real operator norms.
		Thus every $G_{x,j}$ is dense.
		
		The Baire category theorem now shows that
		\[
		\bigcap_{x\in\mathcal P_{N,t}}
		\ \bigcap_{j\ge1}G_{x,j}
		\]
		is a dense $G_\delta$ subset of $C(X;\R)$.
		Every function in this intersection has unbounded
		partial sums on the chosen subsequence at every
		$x\in\mathcal P_{N,t}$.
		Since each individual partial sum is finite,
		\[
		\limsup_{n\to\infty}|S_n^{(t)}f(x)|=\infty
		\qquad(x\in\mathcal P_{N,t}).
		\]
	\end{proof}
	
	\begin{example}\label{periodcomparison}
		For $N=4$, the words $(0,2)$ and $(0,0,2)$ give
		\[
		x_2=\frac2{4^2-1}=\frac2{15},\qquad
		x_3=\frac2{4^3-1}=\frac2{63}.
		\]
		Their least coding periods are two and three.
		Taking $t=1$ in Theorem~\ref{family}, with the seed $\{0,-1\}$,
		gives
		\[
		\int_X|D_{2k}(x_2-y)|\,d\mu(y)\ge A_{4,1,x_2}k,
		\qquad
		\int_X|D_{3k}(x_3-y)|\,d\mu(y)\ge A_{4,1,x_3}k.
		\]
		The same real continuous function can have unbounded sums at
		both points and, more generally, at every point of $\mathcal P_4$.
		Here $\mathcal P_{4,1}=\mathcal P_4$.
	\end{example}
	
	\begin{example}
		For $(8,\{0,4\},\{0,7\})$, Theorem~\ref{family} with $t=1$
		gives linear lower bounds at $4/63$ along $D_{2k}$ and at
		$4/511$ along $D_{3k}$.
		Example~\ref{nonsquare} also supplies the complete multipliers
		$5^j$. For each such multiplier, the theorem applies on
		$\mathcal P_{8,5^j}$.
		For $(16,\{0,8\},\{0,15\})$, the unscaled result gives the
		corresponding bound at $8/255$.
		Corollary~\ref{congruence} with $(b,s)=(4,2)$ again gives all
		$5^k$ as complete multipliers.
		Strong separation holds in both examples.
		The Hausdorff dimensions of their supports are $\log2/\log8$ and $\log2/\log16$,
		respectively, by the similarity dimension formula
		\cite{Hutchinson}. Both dimensions differ from the Hausdorff dimension 1/2 of the support of the quarter-Cantor measure.
	\end{example}
	
	For comparison, the standard spectrum associated with
	$(N,\{0,N/2\},\{0,1\})$ satisfies the convergence hypothesis
	of \cite[Theorems~1.1 and~1.2]{AJL} with $\tau=1$.
	Indeed, the sine sum in \eqref{AJLcondition} is at most
	$\pi N/[2(N-1)^2]\le2\pi/9<1$ for every even $N\ge4$.
	Having established divergence for the Dirichlet sums, we now examine the extent to which this phenomenon persists under Poisson and heat summation.
	
	\subsection{Poisson and heat kernels}
	
	Fix a complete integer $t\ge1$ and write
	\[
	\Lambda^{(t)}=t\Lambda.
	\]
	We keep the measure $\mu$ and its support $X$.
	On the complex Hilbert space $L^2(\mu)$, define the nonnegative self-adjoint operator
	\[
	A^{(t)}e_\lambda=\lambda^2e_\lambda
	\qquad(\lambda\in\Lambda^{(t)}),
	\]
	with domain
	\[
	\mathcal D(A^{(t)})
	=
	\left\{
	f\in L^2(\mu):
	\sum_{\lambda\in\Lambda^{(t)}}
	\lambda^4|\widehat f(\lambda)|^2<\infty
	\right\}.
	\]
	The operator $A^{(t)}$ depends on the chosen spectral pair.
    Following the usual semigroup construction \cite{Davies,Stein},
	for $s,u>0$ put
    \[
    P_s^{(t)}f=e^{-s\sqrt{A^{(t)}}}f,\qquad
	H_u^{(t)}f=e^{-uA^{(t)}}f,
	\]
	with kernels
	\begin{equation}\label{full}
		\begin{split}
			K_s^{P,(t)}(x,y)
			&=
			\sum_{\lambda\in\Lambda^{(t)}}
			e^{-s|\lambda|}e^{2\pi i\lambda(x-y)},\\
			K_u^{H,(t)}(x,y)
			&=
			\sum_{\lambda\in\Lambda^{(t)}}
			e^{-u\lambda^2}e^{2\pi i\lambda(x-y)}.
		\end{split}
	\end{equation}
	Using $(2\pi\lambda)^2$ in the definition of $A^{(t)}$
    rescales the Poisson and heat parameters by $2\pi$ and
    $4\pi^2$, respectively.
	
	The following convergence statements are consequences
    of Parseval's identity. The lattice inclusion
    $\Lambda^{(t)}\subset\Z$ also gives continuous integral kernels.
	
	\begin{theorem}\label{L2}
		For every $s,u>0$, the series in \eqref{full} converge
		absolutely and uniformly on $X\times X$, define continuous
		kernels, and represent $P_s^{(t)},H_u^{(t)}$ by integration
		against $\mu$. Both families are contraction semigroups
		on $L^2(\mu)$. For every $f\in L^2(\mu)$, one also has
		\[
		\|S_n^{(t)}f-f\|_2\longrightarrow0,
		\]
		and
		\[
		\|P_s^{(t)}f-f\|_2\longrightarrow0
		\quad(s\to0^+),\qquad
		\|H_u^{(t)}f-f\|_2\longrightarrow0
		\quad(u\to0^+).
		\]
	\end{theorem}
	
	\begin{proof}
		Since $\Lambda^{(t)}\subset\Z$, the absolute sums are bounded by convergent exponential or Gaussian series over $\Z$. These bounds are uniform in $x,y$ and locally uniform in the positive time parameter. The Weierstrass test proves continuity.
		Since $\mu$ is a probability measure,
		$L^2(\mu)\subset L^1(\mu)$; uniform absolute convergence
		permits termwise integration. The orthonormal basis gives the
		multiplier formulas, the semigroup law, and the $L^2$
		contraction bounds.
		
		Since $\Lambda_n^{(t)}$ increases to $\Lambda^{(t)}$,
		Parseval gives
		\[
		\|S_n^{(t)}f-f\|_2^2
		=
		\sum_{\lambda\in
			\Lambda^{(t)}\setminus\Lambda_n^{(t)}}
		|\widehat f(\lambda)|^2
		\longrightarrow0.
		\]
		Finally, for $F=P$ or $H$, put
		$\psi(\lambda)=|\lambda|$ or $\lambda^2$, respectively.
		Then
		\[
		\|F_v^{(t)}f-f\|_2^2
		=
		\sum_{\lambda\in\Lambda^{(t)}}
		|e^{-v\psi(\lambda)}-1|^2
		|\widehat f(\lambda)|^2
		\longrightarrow0
		\qquad(v\to0^+)
		\]
		by dominated convergence.
	\end{proof}
	
	The Poisson and heat kernels are related by the
    subordination formula \cite{Stein}.
	
	\begin{lemma}\label{sub}
		For $s>0$,
		\begin{equation}\label{subord}
			K_s^{P,(t)}(x,y)
			=
			\frac{s}{2\sqrt\pi}
			\int_0^\infty
			u^{-3/2}e^{-s^2/(4u)}
			K_u^{H,(t)}(x,y)\,du.
		\end{equation}
		Consequently, if the full Poisson kernel $L^1$-norms are unbounded
		as $s\to0^+$ at a point, then the full heat kernel $L^1$-norms are
		also unbounded there. For any fixed $f\in C(X)$, Poisson
		unboundedness as $s\to0^+$ implies heat unboundedness as
		$u\to0^+$ at the same point.
	\end{lemma}
	
	\begin{proof}
		The density
		\[
		\eta_s(u)
		=
		\frac{s}{2\sqrt\pi}u^{-3/2}e^{-s^2/(4u)}
		\]
		has mass one. Its scalar Laplace transform is
		\[
		\int_0^\infty\eta_s(u)e^{-ua^2}\,du=e^{-sa}
		\qquad(a\ge0).
		\]
		To verify this identity, put
		\[
		I(b)=\int_0^\infty e^{-v^2-b^2/v^2}\,dv
		\qquad(b\ge0).
		\]
		Differentiation for $b>0$, followed by the substitution
		$w=b/v$, gives
		\[
		I'(b)
		=
		-2b\int_0^\infty
		v^{-2}e^{-v^2-b^2/v^2}\,dv
		=-2I(b).
		\]
		Since $I(0)=\sqrt\pi/2$, it follows that
		\[
		I(b)=\frac{\sqrt\pi}{2}e^{-2b}.
		\]
		The substitution $v=s/(2\sqrt u)$ now proves the scalar
		identity, including the mass-one assertion when $a=0$.
		
		Moreover,
		\[
		\sum_{\lambda\in\Lambda^{(t)}}
		\int_0^\infty
		\eta_s(u)e^{-u\lambda^2}\,du
		=
		\sum_{\lambda\in\Lambda^{(t)}}e^{-s|\lambda|}
		<\infty.
		\]
		Fubini's theorem therefore permits interchange of the sum and integral, proving \eqref{subord}.
		
		Taking absolute values and integrating in $y$ gives
		\[
		\int_X|K_s^{P,(t)}(x,y)|\,d\mu(y)
		\le
		\int_0^\infty\eta_s(u)
		\left(\int_X|K_u^{H,(t)}(x,y)|\,d\mu(y)\right)\,du.
		\]
		For every $\delta>0$, the heat kernel norms are uniformly
		bounded for $u\ge\delta$ by the Gaussian lattice series.
		Hence boundedness near zero would imply boundedness for
		all $u>0$, and therefore boundedness of the Poisson norms.
		The same argument applied to $H_u^{(t)}f(x)$ proves the
		assertion for a fixed continuous function.
	\end{proof}
	
	For the dilated two-seed spectrum, put
	\[
	\mathcal A_n^{(t)}
	=
	\left\{
	t(N-1)\sum_{j=0}^{n-1}\varepsilon_jN^j:
	\varepsilon_j\in\{0,1\}
	\right\},
	\qquad
	\mathcal A^{(t)}=\bigcup_{n\ge0}\mathcal A_n^{(t)}.
	\]
	The seed $\{0,-t\}$ gives the decomposition
	\begin{equation}\label{finite}
		\begin{gathered}
			\Lambda_n^{(t)}
			=
			\mathcal A_n^{(t)}
			\mathbin{\dot\cup}
			\bigl(-t-\mathcal A_n^{(t)}\bigr),\\
			\Lambda^{(t)}
			=
			\mathcal A^{(t)}
			\mathbin{\dot\cup}
			\bigl(-t-\mathcal A^{(t)}\bigr),\\
			\#\Lambda_n^{(t)}=2^{n+1},\qquad
			|\lambda|\le tN^n
			\quad(\lambda\in\Lambda_n^{(t)}).
		\end{gathered}
	\end{equation}
	
	This decomposition gives explicit formulas for the full kernels.

	\begin{proposition}\label{product}
		For $s,u>0$ and real $v$, define
		\[
		\begin{split}
			G_s^{(t)}(v)
			&=
			\prod_{j=0}^\infty
			\left(
			1+e^{-st(N-1)N^j}
			e^{2\pi it(N-1)N^jv}
			\right),\\
			U_u^{(t)}(v)
			&=
			\sum_{\gamma\in\mathcal A^{(t)}}
			e^{-u\gamma^2}e^{2\pi i\gamma v},\\
			V_u^{(t)}(v)
			&=
			\sum_{\gamma\in\mathcal A^{(t)}}
			e^{-u(\gamma+t)^2}e^{2\pi i\gamma v}.
		\end{split}
		\]
		The product and the two series converge absolutely and
		uniformly in $v$ for each positive parameter.
		The full kernels satisfy
		\begin{align}
			K_s^{P,(t)}(x,y)
			&=
			G_s^{(t)}(x-y)
			+e^{-st}e^{-2\pi it(x-y)}
			G_s^{(t)}(y-x),\label{Pproduct}\\
			K_u^{H,(t)}(x,y)
			&=
			U_u^{(t)}(x-y)
			+e^{-2\pi it(x-y)}
			V_u^{(t)}(y-x).\label{Hsplit}
		\end{align}
	\end{proposition}
	
	\begin{proof}
		Set $a_j=t(N-1)N^j$. Since
		$\sum_j e^{-sa_j}<\infty$, the partial products for
		$G_s^{(t)}$ converge uniformly: the sum of the absolute
		values of all their terms is bounded by
		\[
		\prod_{j\ge0}(1+e^{-sa_j})
		\le
		\exp\left(\sum_{j\ge0}e^{-sa_j}\right)<\infty.
		\]
		Expanding a finite product gives the sum over
		$\mathcal A_n^{(t)}$. Each frequency has a unique finite
		expansion. The uniform bound on the absolute sum
		therefore allows passage to the limit and gives
		\[
		G_s^{(t)}(v)
		=
		\sum_{\gamma\in\mathcal A^{(t)}}
		e^{-s\gamma}e^{2\pi i\gamma v}.
		\]
		Absolute convergence of $U_u^{(t)}$ and $V_u^{(t)}$
		follows from $\mathcal A^{(t)}\subset\Z_{\ge0}$ and
		the convergent Gaussian series on this lattice.
		
		By \eqref{finite}, the second branch consists of
		$\lambda=-t-\gamma$, $\gamma\in\mathcal A^{(t)}$.
		For such $\lambda$,
		\[
		|\lambda|=t+\gamma,\qquad
		\lambda^2=(t+\gamma)^2.
		\]
		Splitting the absolutely convergent kernels into the
		two disjoint branches proves \eqref{Pproduct}
		and \eqref{Hsplit}.
	\end{proof}
	
	The uniform boundedness principle gives the following criterion for pointwise unboundedness of the full means. The residual-set conclusion follows from Baire's theorem.
	
	\begin{proposition}\label{fullcriterion}
		Fix the dilated spectrum in Theorem~\ref{family},
		a point $x\in X$, and $F=P$ or $H$. Write
		\[
		M_F^{(t)}(x)
		=
		\sup_{0<v\le1}
		\int_X|K_v^{F,(t)}(x,y)|\,d\mu(y).
		\]
		Then $M_F^{(t)}(x)<\infty$ if and only if
		\[
		\sup_{0<v\le1}|F_v^{(t)}f(x)|<\infty
		\]
		for every $f\in C(X;\R)$.
		If $M_F^{(t)}(x)=\infty$, the set
		\[
		\left\{
		f\in C(X;\R):
		\limsup_{v\to0^+}|F_v^{(t)}f(x)|=\infty
		\right\}
		\]
		is a dense $G_\delta$ subset of $C(X;\R)$.
		
		In particular, if $M_P^{(t)}(x)=\infty$ for every $x$
		in a countable set $E\subset X$, then a dense $G_\delta$
		set of real continuous functions satisfies
		\[
		\limsup_{s\to0^+}|P_s^{(t)}f(x)|
		=
		\limsup_{u\to0^+}|H_u^{(t)}f(x)|
		=\infty
		\qquad(x\in E).
		\]
	\end{proposition}
	
	\begin{proof}
		For fixed $v>0$, the map
		\[
		L_vf=F_v^{(t)}f(x)
		\]
		is a bounded functional on $C(X;\mathbb C)$ with norm
		\[
		\|L_v\|
		=
		\int_X|K_v^{F,(t)}(x,y)|\,d\mu(y).
		\]
		This is the kernel norm identity proved in
        Theorem~\ref{transfer}, applied to the continuous kernel
        $K_v^{F,(t)}(x,\cdot)$. The same proof gives
        $\|L_v\|_{\mathbb C}/2\le\|L_v\|_{\mathbb R}
        \le\|L_v\|_{\mathbb C}$.
		
		If $M_F^{(t)}(x)<\infty$, boundedness for every continuous
		function follows immediately. Conversely, boundedness
		for every real continuous function implies bounded real
		operator norms by the uniform boundedness principle.
		The comparison of real and complex norms then gives $M_F^{(t)}(x)<\infty$.
		
		Suppose that $M_F^{(t)}(x)=\infty$.
		For every $\delta>0$, the kernel norms are uniformly
		bounded on $[\delta,1]$ by the lattice series in the
		proof of Theorem~\ref{L2}. Hence they are unbounded on
		every interval $(0,1/m)$.
		For positive integers $j,m$, set
		\[
		\mathcal U_{j,m}
		=
		\bigcup_{0<v<1/m}
		\{f\in C(X;\R):|F_v^{(t)}f(x)|>j\}.
		\]
		Each set is open.
		If an open ball $B(f_0,\varepsilon)$ were disjoint from
		$\mathcal U_{j,m}$, then the estimates at $f_0$ and
		$f_0+(\varepsilon/2)h$, $\|h\|_\infty\le1$, would give
		\[
		|L_vh|\le\frac{4j}{\varepsilon}
		\qquad(0<v<1/m),
		\]
		contradicting the unbounded real operator norms.
		Thus every $\mathcal U_{j,m}$ is dense.
		Their countable intersection is a dense $G_\delta$
		and is exactly the asserted divergence set.
		
		If the Poisson norms are unbounded at every $x\in E$,
		intersect these residual sets over the countable set
		$E$. For each resulting function and each $x\in E$,
		Poisson unboundedness implies heat unboundedness by
		Lemma~\ref{sub}.
	\end{proof}
	
	For the finite-level regularizations in \eqref{truncatedintro}, the kernels are
	\[
	\begin{split}
		K_{n,s}^{P,(t)}(x,y)
		&=
		\sum_{\lambda\in\Lambda_n^{(t)}}
		e^{-s|\lambda|}e^{2\pi i\lambda(x-y)},\\
		K_{n,u}^{H,(t)}(x,y)
		&=
		\sum_{\lambda\in\Lambda_n^{(t)}}
		e^{-u\lambda^2}e^{2\pi i\lambda(x-y)}.
	\end{split}
	\]
	The following estimate compares these kernels with the Dirichlet
	kernels. Together with Theorem~\ref{family}, it proves
	Corollary~\ref{regularization}.
	
	\begin{lemma}\label{regularizationbounds}
		For every integer $n\ge0$, every $s,u>0$, and all $x,y\in X$,
		\[
		\begin{aligned}
			|K_{n,s}^{P,(t)}(x,y)-D_n^{(t)}(x-y)|
			&\le st(2N)^n,\\
			|K_{n,u}^{H,(t)}(x,y)-D_n^{(t)}(x-y)|
			&\le ut^2(2N^2)^n.
		\end{aligned}
		\]
		With $s_n,u_n$ as in Corollary~\ref{regularization}, for
		$x\in\mathcal P_{N,t}$ and a coding period $r$,
		\[
		\begin{aligned}
			\|K_{rk,s_{rk}}^{P,(t)}(x,\cdot)\|_1
			&\ge A_{N,t,x}k-1,\\
			\|K_{rk,u_{rk}}^{H,(t)}(x,\cdot)\|_1
			&\ge A_{N,t,x}k-1
			\qquad(k\ge1).
		\end{aligned}
		\]
	\end{lemma}
	
	\begin{proof}
		For $v\ge0$, $0\le1-e^{-v}\le v$.
		By \eqref{finite},
		\[
		\sum_{\lambda\in\Lambda_n^{(t)}}
		(1-e^{-s|\lambda|})
		\le s\sum_{\gamma\in\mathcal A_n^{(t)}}(2\gamma+t)
		=st2^nN^n=st(2N)^n.
		\]
		Since $|\lambda|\le tN^n$ on $\Lambda_n^{(t)}$, we also have
		\[
		\sum_{\lambda\in\Lambda_n^{(t)}}\lambda^2
		\le tN^n\sum_{\lambda\in\Lambda_n^{(t)}}|\lambda|
		=t^2(2N^2)^n.
		\]
		Triangle inequalities prove the
		uniform estimates. At the prescribed times the error
		is at most one, so the kernel lower bounds follow
		from Theorem~\ref{family}.
	\end{proof}
	
	\begin{proof}[Proof of Corollary~\ref{regularization}]
		Lemma~\ref{regularizationbounds} and $\mu(X)=1$ give
		\[
		\begin{split}
			|P_{n,s_n}^{\mathrm{tr},(t)}f(x)-S_n^{(t)}f(x)|
			&\le\|f\|_\infty,\\
			|H_{n,u_n}^{\mathrm{tr},(t)}f(x)-S_n^{(t)}f(x)|
			&\le\|f\|_\infty.
		\end{split}
		\]
		These uniform error bounds preserve the unboundedness in Theorem~\ref{family}.
		
		For the $L^2$ statements, orthonormality gives the
		following operator-norm estimates
		\[
		\|P_{n,s_n}^{\mathrm{tr},(t)}f-S_n^{(t)}f\|_2
		\le s_ntN^n\|f\|_2
		=2^{-n}\|f\|_2,
		\]
		and
		\[
		\|H_{n,u_n}^{\mathrm{tr},(t)}f-S_n^{(t)}f\|_2
		\le u_nt^2N^{2n}\|f\|_2
		=2^{-n}\|f\|_2.
		\]
		Combining these inequalities with
		Theorem~\ref{L2} proves $L^2$ convergence.
	\end{proof}

	\begin{example}\label{truncatedquarter}
		For \(N=4\) and \(t=1\), Corollary \ref{regularization} applies with \(s_n=8^{-n}\) and \(u_n=32^{-n}\). Thus a residual set of real continuous functions has unbounded truncated Poisson and heat means at every point of \(P_4\), including \(2/15\) and \(2/63\), although both regularizations converge in \(L^2(\mu)\).
	\end{example}

\begin{remark}
For the full means, it remains to determine whether
$M_P^{(t)}(x)$ or $M_H^{(t)}(x)$ is infinite for $x\in\mathcal P_{N,t}$.
Proposition~\ref{fullcriterion} would then give pointwise unboundedness for a residual set of continuous functions.
The finite-level estimate above does not control the omitted tail: at the chosen parameters, the next positive frequency $t(N-1)N^n$ has Poisson and heat weights
\[
 \exp(-(N-1)2^{-n})\longrightarrow1,
 \qquad \exp(-(N-1)^2 2^{-n})\longrightarrow1,
\]
respectively. Thus the divergence proved for the truncated means does not settle this question for the full means.
\end{remark}

	\noindent{\bf Acknowledgments}
	
	The authors used ChatGPT to assist with language editing, organization, and checking intermediate arguments. The authors are responsible for the mathematical content and the final version of the manuscript.
	
	\medskip
	
	\noindent{\bf Competing Interests}
	
	The authors declare that they have no competing interests.

\end{document}